\documentclass[12pt,letterpaper]{article}
\usepackage[T1]{fontenc}
\usepackage{mathtools,amsthm,amssymb}
\usepackage{txfonts}
\usepackage{microtype}
\usepackage[letterpaper,textwidth=160mm,textheight=235mm,centering]{geometry}
\usepackage{indentfirst,needspace,cite}
\usepackage[colorlinks=true,linkcolor=blue,urlcolor=blue,citecolor=blue]{hyperref}

\newtheorem{thm}{Theorem}[section]
\newtheorem{lem}{Lemma}[section]

\newtheorem{conj}{Conjecture}[section]
\newtheorem{claim}{Claim}[section]

\makeatletter
\renewcommand{\@maketitle}{%
  \newpage\null\vskip 1em
  \begin{center}
    {\Large\@title\par}%
    \ifx\@author\@empty\else
      \vskip 1em{\normalsize\begin{tabular}[t]{c}\@author\end{tabular}\par}%
    \fi
    \ifx\@date\@empty\else\vskip .75em{\normalsize\@date\par}\fi
  \end{center}\par\vskip 1em}
\makeatother

\hypersetup{pdftitle={A proof of the Ota-Sanka conjecture on Hamilton cycles},
pdfauthor={Xiaozheng Chen, Ao Fan, Ruifang Liu},pdfsubject={Ota and Sanka, Problem 1.8}}

\begin{document}

\title{A proof of the Ota-Sanka conjecture on Hamilton cycles\footnote{Supported by National Natural Science Foundation of China
{(Nos. 12371361 and 12301457)} and Distinguished Youth Foundation of Henan Province {(No. 242300421045)}.}}
\author{{\bfseries Xiaozheng Chen, Ao Fan, Ruifang Liu}\thanks{Corresponding author. E-mail address: rfliu@zzu.edu.cn (R. Liu).}\\
{\footnotesize School of Mathematics and Statistics, Zhengzhou University, Zhengzhou, Henan 450001, China}}
\date{}
\maketitle
{\flushleft\large\bf Abstract}
A graph $G$ is said to be $2K_2$-free if $G$ does not contain $2K_2$ as its induced subgraph. For $2K_2$-free graphs of order at least three, Broersma, Patel and Pyatkin [J. Graph Theory, 2014] proved that $25$-toughness guarantees a Hamilton cycle. Shan [J. Graph Theory, 2020] lowered the toughness bound to $3$. Ota and Sanka [J. Graph Theory, 2022] further reduced the toughness bound from $3$ to $2$. For each integer $\ell\ge1$, Chv\'atal constructed a split graph $G_\ell$ with toughness $\frac{3\ell}{2\ell+1}$ and no Hamilton cycle, implying that the toughness bound is at least $\frac32$.
Therefore, Ota and Sanka [J. Graph Theory, 2022] conjectured that every $\frac32$-tough $2K_2$-free graph of order at least three has a Hamilton cycle. In this paper, we completely confirm the Ota-Sanka conjecture.

\begin{flushleft}
\textbf{Keywords:} Ota-Sanka conjecture; toughness; $2K_2$-free graph; Hamilton cycle
\end{flushleft}
\textbf{AMS Classification:} 05C45; 05C42

\section{Introduction}

Let $G$ be a finite simple graph with vertex set $V(G)$ and edge set $E(G)$. For distinct vertices $u,v\in V(G)$, we write $u\sim v$ if $uv\in E(G)$ and $u\nsim v$ if $uv\notin E(G)$. For a vertex $v\in V(G)$, let $N_G(v)$ denote its neighborhood, and let $d_G(v)=|N_G(v)|$  be its degree. For a vertex subset $S\subseteq V(G)$, let $G[S]$ be the subgraph of $G$ induced by $S$, and write $G-S=G[V(G)\setminus S]$ and $N_G(S)=\{v\in V(G)\setminus S:N_G(v)\cap S\ne\emptyset\}$.
Let $N_S(v)=N_G(v)\cap S$ and $d_S(v)=|N_S(v)|$.  Given a graph $H$, we say that $G$ is $H$-free if $G$ does not contain
$H$ as an induced subgraph. A \emph{Hamilton cycle} of $G$ is a cycle containing every vertex of $G$. We write $\alpha(G)$, $\omega(G)$ and $\Delta(G)$ for the independence number, clique number and maximum degree of $G$, respectively. For undefined terminology and notation, one can refer to \cite{Bondy2008}.

Chv\'atal \cite{Chvatal1973} introduced the \emph{toughness} $\tau(G)$ of a graph $G$. Let $c(G)$ denote the number of components of $G$. For a noncomplete graph $G$, the toughness is defined as
$$\tau(G)=\min\left\{\frac{|S|}{c(G-S)}: S\subseteq V(G),\ c(G-S)\ge2\right\}.$$ If $G$ is complete, we set $\tau(G)=\infty$. A graph $G$ is $t$-tough if $\tau(G)\ge t$. It is easy to see that every Hamiltonian graph is $1$-tough, but the converse does not hold. The following conjecture, known as Chv\'atal's toughness conjecture, is still open.

\begin{conj}[Chv\'atal {\cite{Chvatal1973}}]\label{conj:chvatal}
There exists a constant $t_0>0$ such that every $t_0$-tough graph of order at least three has a Hamilton cycle.
\end{conj}

Conjecture \ref{conj:chvatal} is still open. Bauer, Broersma and Veldman \cite{Bauer2000a} constructed $t$-tough non-Hamiltonian graphs for any $t<\frac94$, thereby proving that $t_0\ge\frac94$ if Chv\'atal's toughness conjecture holds. This conjecture has been verified for a number of well-studied graph classes. For graphs of order at least three, Kratsch, Lehel and M\"uller \cite{Kratsch1996} showed that $\frac32$-toughness suffices in split graphs. B\"ohme, Harant and Tk\'a\v{c} \cite{Bohme1999} proved that more than one tough chordal planar graphs are Hamiltonian, and Kabela and Kaiser \cite{Kabela2017} proved that $10$-toughness suffices for a Hamilton cycle in chordal graphs. Very recently, Shan \cite{Shan2026c} confirmed Conjecture \ref{conj:chvatal} with $t_0=4$ for dense almost regular graphs.

Further cases arise by forbidding a single induced subgraph. Let $G$ be a graph of order at least three. Jung \cite{Jung1978} proved that if $G$ is $P_4$-free, then $G$ is Hamiltonian if and only if it is $1$-tough. Nikoghosyan \cite{Nikoghosyan2013} proved that $1$-toughness also suffices for $(P_3\cup P_1)$-free graphs and conjectured that $1$-toughness suffices for $(P_4\cup P_1)$-free graphs. For the latter class, Shan \cite{Shan2026a} proved that $23$-toughness guarantees a Hamilton cycle. Lu, Wu and Zhou \cite{Lu2026} lowered this bound to $7$. Very recently, Chen \cite{Chen2026} proved that every $1$-tough $(P_4\cup P_1)$-free graph of order at least three has a Hamilton cycle, which confirms Nikoghosyan's conjecture. Gao and Shan \cite{Gao2022} proved that $7$-toughness guarantees a Hamilton cycle in $(P_3\cup 2P_1)$-free graphs. For every integer $k\ge3$, Xu, Li and Zhou \cite{Xu2024} showed that $(k-1)$-toughness suffices for $(P_2\cup kP_1)$-free graphs. Note that both $P_2\cup P_3$ and $2P_2\cup P_1$ contain an induced $2K_2$. Hence the following two results concern graph classes that contain every $2K_2$-free graph. Shan \cite{Shan2021} proved that $15$-toughness suffices for $(P_2\cup P_3)$-free graphs, and Shan and Tanyel \cite{Shan2026b} proved that $11$-toughness suffices for $(2P_2\cup P_1)$-free graphs.

Lower bounds on toughness also give sufficient conditions for the existence of spanning regular subgraphs. For a positive integer $k$,
a \emph{$k$-factor} of $G$ is a spanning $k$-regular subgraph. Enomoto, Jackson, Katerinis and Saito \cite{Enomoto1985} proved that every $k$-tough graph of order $n\ge k+1$ has a $k$-factor whenever $kn$ is even. For $k=2$, the bound $2$ is best possible. Bauer, Katona, Kratsch and Veldman \cite{Bauer2000b} proved that $\frac32$-toughness suffices for a $2$-factor in graphs of order at least three in which every induced
cycle has length at most five. Note that an induced cycle of length at least six contains an induced $2K_2$. Hence, as Ota and Sanka
\cite{Ota2022} observed, every $\frac32$-tough $2K_2$-free graph of order at least three has a $2$-factor.

For $2K_2$-free graphs of order at least three, Mou and Pasechnik \cite{Mou2016} proved that $1$-toughness guarantees a closed
spanning walk visiting each vertex at most twice. Chen, Ellingham, Saito and Shan \cite{Chen2017} proved that, under $\frac32$-toughness, such a walk can be chosen to use each edge at most once. Thus, its edges form a connected spanning subgraph in which each vertex has degree two or four. For a Hamilton cycle, each vertex must have degree two in this subgraph. Li, Broersma and Zhang \cite{Li2016} constructed $1$-tough $2K_2$-free graphs with no Hamilton cycle. Broersma, Patel and Pyatkin \cite{Broersma2014} proved that every $25$-tough $2K_2$-free graph of order at least three has a Hamilton cycle. Shan \cite{Shan2020} reduced the sufficient toughness bound from $25$ to $3$. Ota and Sanka \cite{Ota2022} further reduced the toughness bound from $3$ to $2$ as follows.

\begin{thm}[Ota and Sanka {\cite{Ota2022}}]\label{thm:ota-sanka}
Every $2$-tough $2K_2$-free graph of order at least three has a Hamilton cycle.
\end{thm}

A \emph{split graph} is a graph whose vertex set can be partitioned into a clique and an independent set. Chv\'atal \cite{Chvatal1973} constructed a sequence $\{G_\ell\}_{\ell=1}^{\infty}$ of split graphs with no Hamilton cycle and with $\tau(G_\ell)=\frac{3\ell}{2\ell+1}$. Note that $\tau(G_\ell)$ tends to $\frac32$ from below and every split graph is $2K_2$-free. Hence no toughness bound smaller than $\frac32$ can guarantee a Hamilton cycle in all $2K_2$-free graphs. Therefore, Ota and Sanka \cite{Ota2022} proposed the following conjecture.

\begin{conj}[Ota and Sanka {\cite{Ota2022}}]\label{conj:ota-sanka}
Every $\frac32$-tough $2K_2$-free graph of order at least three has a Hamilton cycle.
\end{conj}

In this paper, we completely confirm Conjecture~\ref{conj:ota-sanka}.

\begin{thm}\label{thm:main}
Let $G$ be a $2K_2$-free graph of order $n\ge3$. If $\tau(G)\ge\frac32$, then $G$ has a Hamilton cycle.
\end{thm}

We first outline the proof of the main theorem. Let $G^*$ be a non-Hamiltonian $\frac{3}{2}$-tough $2K_2$-free graph of order $n\ge 3$. In Section~\ref{sec:structural}, we use a matching to find a dominating cycle through an arbitrary maximum independent set $I$. Cycle exchanges then give a cycle of order $n-1$ through $I$. Let $D=\{z\in V(G^*):G^*-z\text{ has a Hamilton cycle}\}$. Among all pairs $(I,u)$ with $I$ a maximum independent set and $u\in D\setminus I$, we first maximize $|I\cap D|$ and then, subject to this, maximize $|N_I(u)|$. Subject to both conditions, we choose $(I,u)$ so that $d_{G^*}(u)$ is as large as possible. For this pair, we construct a second maximum independent set $I'$ with $I_0=I\cap I'\ne\emptyset$. In Section~\ref{sec:final-cut}, at most two path rotations give an upper bound on $|N_{G^*}(I_0)|$ that contradicts the $\frac{3}{2}$-toughness of $G^*$.

\section{Preliminaries}\label{sec:structural}

Suppose that $G^*$ is a non-Hamiltonian $\frac{3}{2}$-tough $2K_2$-free graph of order $n\ge 3$. By the definition of toughness, every set $S\subseteq V(G^*)$ with $c(G^*-S)\ge2$ satisfies
\begin{equation}\label{eq:counterexample-toughness}
|S|\ge\tau(G^*)\,c(G^*-S)\ge\frac32\,c(G^*-S).
\end{equation}
Write $\alpha=\alpha(G^*)$. Since $G^*$ is noncomplete, $\alpha\ge2$. Choose two nonadjacent vertices $x,y$ of $G^*$ and let $S=V(G^*)\setminus\{x,y\}$. Then $|S|=n-2$ and $c(G^*-S)=2$. By~\eqref{eq:counterexample-toughness}, we have $n-2=|S|\ge\frac32\cdot2=3$, and hence $n\ge5$. For $X,Y\subseteq V(G^*)$, let $N_X(Y)=X\cap N_{G^*}(Y)$.
We first use toughness to obtain a lower bound on the size of the neighborhood of an independent set.

\begin{lem}\label{lem2.1}
Let $G$ be a $\frac{3}{2}$-tough graph of order at least three, and let $I$ be a nonempty independent set of $G$. Then $2|N_G(I)|\ge 3|I|$.
Moreover, if $I\cup N_G(I)\ne V(G)$, then $2|N_G(I)|\ge 3(|I|+1).$
\end{lem}
\begin{proof}
Let $S=N_G(I)$. Since $I$ is independent, $c(G-S)\ge |I|$. If $c(G-S)\ge2$, then $S$ is a vertex cut of $G$. By the definition of toughness and the assumption $\tau(G)\ge\frac32$, we have $$2|N_G(I)|=2|S|\ge 2\tau(G)\,c(G-S)\ge 3c(G-S)\ge 3|I|.$$ If $c(G-S)=1$, then $G-S$ consists of a single vertex of $I$. In this case, $2|N_G(I)|=2(|V(G)|-1)\ge4>3|I|$. Moreover, if $I\cup S\ne V(G)$, then any vertex outside $I\cup S$ lies in a component of $G-S$ disjoint from $I$. Thus, $c(G-S)\ge |I|+1\ge2.$ This implies that $2|N_G(I)|\ge 3c(G-S)\ge 3(|I|+1)$.
\end{proof}
To join disjoint paths and compare neighborhoods by inclusion, we give the following properties of $2K_2$-free graphs.
\begin{lem}\label{lem2.2}
Every $2K_2$-free graph $G$ has the following two properties.\\
(i) If $xy$ and $uv$ are vertex-disjoint edges, then at least one of $xu$, $xv$, $yu$ and $yv$ is an edge.\\
(ii) If $I$ is an independent set and $x\nsim y$, then $N_I(x)\subseteq N_I(y)$ or $N_I(y)\subseteq N_I(x)$. In particular, let $U\subseteq V(G)$ be a nonempty independent set with $U\cap I=\emptyset$. Then there is a vertex $u\in U$ with $N_I(u)=N_I(U)$.
\end{lem}
\begin{proof}
\textup{(i)} Let $G$ be a $2K_2$-free graph. Suppose that none of $xu$, $xv$, $yu$ and $yv$ is an edge of $G$. Then the only edges
of $G[\{x,y,u,v\}]$ are the two disjoint edges $xy$ and $uv$. Hence $G[\{x,y,u,v\}]\cong 2K_2$, a contradiction.

\textup{(ii)} Suppose to the contrary that $N_I(x)\nsubseteq N_I(y)$ and $N_I(y)\nsubseteq N_I(x)$. Choose
$u\in N_I(x)\setminus N_I(y)$ and $v\in N_I(y)\setminus N_I(x)$. By the choice of $u$ and $v$, we have $xu,yv\in E(G)$ and $yu,xv\notin E(G)$. By hypothesis and the independence of $I$, we have $xy\notin E(G)$ and $uv\notin E(G)$, respectively. Thus, $x,u,y,v$ induce a copy of $2K_2$ with edges $xu$ and $yv$, a contradiction.

Finally, choose $u\in U$ with $|N_I(u)|$ as large as possible. Since $U$ is independent, $N_I(w_1)\subseteq N_I(w_2)$ or $N_I(w_2)\subseteq N_I(w_1)$ for any $w_1,w_2\in U$. By the choice of $u$, we have $N_I(w)\subseteq N_I(u)$ for every $w\in U$. Thus, \(N_I(U)=\bigcup_{w\in U}N_I(w)\subseteq N_I(u)\). Since \(u\in U\), the union contains \(N_I(u)\), and hence \(N_I(U)=N_I(u)\).
\end{proof}

\begin{lem}[Hall {\cite{Hall1935}}]\label{lem2.3}
Let $B$ be a bipartite graph with parts $X$ and $Y$. Then $B$ has a matching covering $X$ if and only if $|N_B(T)|\ge |T|$ for every
$T\subseteq X$.
\end{lem}

We use the neighborhood bound in Lemma~\ref{lem2.1} to verify Hall's condition and construct a linear forest through a prescribed
independent set.

\begin{lem}\label{lem2.4}
Let $I$ be an independent set of $G^*$ with $|I|\ge 2$. Then $G^*$ contains a linear forest $F$ such that $I\subseteq V(F)$ and $d_F(x)=2$ for every $x\in I$.
\end{lem}
\begin{proof}
For every nonempty set $X\subseteq I$, by Lemma~\ref{lem2.1}, we have $2|N_{G^*}(X)|\ge 3|X|$. Construct a bipartite graph $B$ with three copies $x_1,x_2,x_3$ of each vertex $x\in I$ on the left and two copies $y_1,y_2$ of each vertex $y\in N_{G^*}(I)$ on the right. For $1\le i\le 3$ and $1\le j\le 2$, we have $x_i y_j\in E(B)$ if and only if $xy\in E(G^*)$. Let $T$ be a nonempty subset of the left part of $B$, and let $X=\{x\in I:\{x_1,x_2,x_3\}\cap T\ne\emptyset\}$. Each vertex of $X$ has at most three copies in $T$, and the neighbors of $T$ in $B$
are precisely the two copies of each vertex of $N_{G^*}(X)$. Applying Lemma~\ref{lem2.1} to the nonempty independent set $X$,
we obtain $$|N_B(T)|=2|N_{G^*}(X)|\ge 3|X|\ge |T|.$$ Thus, by Lemma~\ref{lem2.3}, $B$ has a matching $M$ covering its left part.

Form a bipartite multigraph $H$ with parts $I$ and $N_{G^*}(I)$ by adding one edge $xy$ for each matching edge $x_i y_j\in M$, keeping parallel edges. The degree of each vertex in $H$ equals the number of its matched copies. All three copies of each $x\in I$ are matched, and each $y\in N_{G^*}(I)$ has only two copies. Thus, $d_H(x)=3$ and $d_H(y)\le 2.$

Consider all spanning subgraphs obtained from this bipartite multigraph by deleting exactly one of the three edges incident with each $x\in I$.
Among these subgraphs, let $F$ be one with the fewest cycles. We count a pair of parallel edges as a cycle of length two. Suppose that $F$ contains a cycle $C$. Since $F$ is bipartite, we may choose $x\in I\cap V(C)$. Let $xy$ be the unique edge at $x$ that was omitted. Since $y\in N_{G^*}(I)$, at most two edges were incident with $y$ before the selection. Thus, $d_F(y)\le 1$ and $y\notin V(C)$. Each vertex
of $C$ is incident with two edges of $C$. By $\Delta(F)\le 2$, we have $d_F(v)=d_C(v)=2$ for every $v\in V(C)$. Then no vertex of $C$ has a neighbor outside $C$ in $F$. Hence $C$ is a component of $F$, and $y$ lies in a different component. Choose an edge $xz$ of $C$ and let $F'=F-xz+xy.$ By construction, $d_{F'}(x)=d_F(x)-1+1=2$. Both $y$ and $z$ lie outside $I$, so $d_{F'}(v)=d_F(v)=2$ for every $v\in I\setminus\{x\}$.
Deleting $xz$ turns the component $C$ into an $x$--$z$ path. Adding $xy$ then joins this path to the component containing $y$ without
creating a cycle. Thus, $F'$ has exactly one fewer cycle than $F$, contrary to the choice of $F$. It follows that $F$ is acyclic. Since $F$ is acyclic and $\Delta(F)\le 2$, it is a linear forest in $G^*$ with $d_F(x)=2$ for every $x\in I$.
\end{proof}

By Lemma~\ref{lem2.4}, we obtain a linear forest in which every vertex of $I$ has degree two. We then apply Lemma~\ref{lem2.2} (i)
to join the components that meet $I$ into a single path.

\begin{lem}\label{lem2.5}
Let $I$ be an independent set of $G^*$ with $|I|\ge 2$. Then $G^*$ contains a path $P$ such that $I\subseteq V(P)$ and both endvertices of $P$ lie outside $I$.
\end{lem}
\begin{proof}
By Lemma~\ref{lem2.4}, there is a linear forest $F$ in $G^*$ in which every vertex of $I$ has degree two.
Consider the path components of $F$ that meet $I$. Since each such path meets $I$, it contains a vertex $x\in I$ with $d_F(x)=2$.
Then the path contains at least three vertices, namely $x$ and its two neighbors in $F$. If at least two paths remain, let $p_1\cdots p_k$ and $q_1\cdots q_\ell$ be any two of them. The terminal edges $p_{k-1}p_k$ and $q_1q_2$ are vertex-disjoint. By Lemma~\ref{lem2.2} (i), we have $p_iq_j\in E(G^*)$ for some $i\in\{k-1,k\}$ and $j\in\{1,2\}$. The edge $p_iq_j$ joins the subpaths $p_1\cdots p_i$ and $q_j\cdots q_\ell$
to form the path $p_1\cdots p_iq_j\cdots q_\ell$. By the choice of $i$ and $j$, only $p_k$ and $q_1$ can be omitted.
Thus, every internal vertex of either original path lies strictly between the endvertices $p_1$ and $q_\ell$ of the new path. In particular, every
vertex of $I$ on either path remains internal. Each joining step reduces the number of paths by one, so the process ends
with a single path $P$. Since every vertex of $I$ remains internal throughout, we have $I\subseteq V(P)$ and both endvertices of $P$ lie outside $I$.
\end{proof}

A cycle $C$ is \emph{dominating} if $V(G^*)\setminus V(C)$ is independent. For a maximum independent set $I$, we use the path from
Lemma~\ref{lem2.5} to construct a dominating cycle through $I$.

\begin{lem}\label{lem2.6}
Every maximum independent set of $G^*$ is contained in a dominating cycle.
\end{lem}
\begin{proof}
Let $I$ be a maximum independent set, and let $S=V(G^*)\setminus I$. Since $|I|=\alpha\ge2$, by Lemma~\ref{lem2.5}, we know that there is a path containing $I$ with both ends in $S$. Let $P=v_0\cdots v_\ell$ be a longest such path. Suppose that an end of $P$ has a neighbor $w\notin V(P)$. Without loss of generality, we may assume that $wv_0\in E(G^*)$. Since $I\subseteq V(P)$, we have $w\notin I$, and hence $w\in S$. Then $wv_0\cdots v_\ell$ is a longer path containing $I$ with both ends $w$ and $v_\ell$ in $S$, contrary to the choice of $P$. Thus, neither $v_0$ nor $v_\ell$ has a neighbor outside $P$. Suppose that $xy\in E(G^*)$ with $x,y\notin V(P)$. By Lemma~\ref{lem2.2} (i) applied to the vertex-disjoint edges
$xy$ and $v_0v_1$, at least one of $xv_0,yv_0,xv_1,yv_1$ belongs to $E(G^*)$. Since $v_0$ has no neighbor outside $P$, neither $xv_0$ nor $yv_0$ is an edge. Thus, $v_1$ is adjacent to $x$ or $y$. We may assume that $xv_1\in E(G^*)$. Then $P'=yxv_1\cdots v_\ell$ is a path. It omits only $v_0$ from $P$ and includes the two new vertices $x$ and $y$, so $|V(P')|=|V(P)|+1$. Since $v_0\notin I$, we still have $I\subseteq V(P')$. Moreover, $y\notin V(P)$ and $I\subseteq V(P)$ imply that $y\in S$. The other end of $P'$ is $v_\ell\in S$. Thus, $P'$ is a longer path containing $I$ with both ends in $S$, contrary to the choice of $P$. Hence $V(G^*)\setminus V(P)$ is independent.

If $v_0v_\ell\in E(G^*)$, then $C=v_0v_1\cdots v_\ell v_0$ is a cycle containing $I$. Since $V(C)=V(P)$ and $V(G^*)\setminus V(P)$ is independent, $C$ is dominating. Now suppose that $v_0v_\ell\notin E(G^*)$. Since $I$ is independent, at least one vertex of $S$ lies between each consecutive pair of vertices of $I$ in their order on $P$. These $|I|-1$ gaps and the two ends of $P$ account for at least $|I|+1$ vertices of $S$. Thus, $\ell+1=|V(P)|\ge 2|I|+1\ge 5$, as $|I|\ge 2$. In particular, the terminal edges $v_0v_1$ and $v_{\ell-1}v_\ell$ are vertex-disjoint.
By Lemma~\ref{lem2.2} (i), some edge joins $\{v_0,v_1\}$ to $\{v_{\ell-1},v_\ell\}$. Since $v_0v_\ell\notin E(G^*)$, at least one of $v_0v_{\ell-1},v_1v_\ell,v_1v_{\ell-1}$ belongs to $E(G^*)$. Choose such an edge $v_iv_j$ with $i<j$. Then $j-i\ge\ell-2\ge2$, so $C=v_iv_{i+1}\cdots v_jv_i$ is a cycle. It contains every vertex of $P$ except possibly $v_0$ and $v_\ell$. Both $v_0$ and $v_\ell$ lie in $S$. Thus, $I\subseteq V(C)$. The set $V(G^*)\setminus V(P)$ is independent,
and neither $v_0$ nor $v_\ell$ has a neighbor in this set. Since $v_0v_\ell\notin E(G^*)$, the set $V(G^*)\setminus V(C)$ is also independent. Hence $C$ is a dominating cycle containing $I$.
\end{proof}

Fix an orientation of a cycle $C$. For each $x\in V(C)$, denote its predecessor and successor on $C$ by $x^-$ and $x^+$, respectively. For $X\subseteq V(C)$, let $X^-=\{x^-:x\in X\}$ and $X^+=\{x^+:x\in X\}$. For distinct $x,y\in V(C)$, let $xCy$ denote the subpath from $x$ to $y$ in the chosen orientation. We take $xCx$ to be the trivial path at $x$.

\begin{lem}\label{lem2.7}
Let $I$ be a maximum independent set of $G^*$ and let $C$ be a dominating cycle containing $I$. Let $U=V(G^*)\setminus V(C)$. If $|U|\ge 2$, then there is a dominating cycle $C'$ satisfying the following two conditions.\\
(i) $I\subseteq V(C')$ and $V(C')\cap U\ne\emptyset$.\\
(ii) For every $v\in V(C)\setminus V(C')$ and every $u\in U$, we have $|N_I(v)|>|N_I(u)|$.
\end{lem}
\begin{proof}

Suppose to the contrary that no dominating cycle satisfies both \textup{(i)} and \textup{(ii)}. Since $C$ is dominating, $U=V(G^*)\setminus V(C)$ is independent. Moreover, $|U|\ge2$ and $I\subseteq V(C)$, so $U$ is nonempty and disjoint from the independent set $I$. Applying Lemma~\ref{lem2.2} (ii) to the $2K_2$-free graph $G^*$, we may choose $u_0\in U$ with $N_I(u_0)=N_I(U)$. Fix an orientation of $C$ and let $A=N_I(u_0)^-=\{z^-:z\in N_I(u_0)\}$, the set of predecessors on $C$ of the neighbors of $u_0$ in $I$.

\begingroup
\renewcommand{\theclaim}{\arabic{claim}}
\begin{claim}\label{cl:no-neighbor-in-A}
$N_A(u_0)=\emptyset$.
\end{claim}
\endgroup
\begin{proof}
Suppose that $u_0b\in E(G^*)$ for some $b\in A$. By the definition of $A$, $b=z^-$ for some $z\in N_I(u_0)$, so $b^+=z\in N_I(u_0)$. Since $u_0\notin V(C)$, replacing the edge $bb^+$ of $C$ by the path $bu_0b^+$ gives a cycle $C'$ with $V(C')=V(C)\cup\{u_0\}$. The vertices outside $C'$ form the independent set $U\setminus\{u_0\}$, so $C'$ is dominating. It satisfies \textup{(i)} because it contains $I$ and $u_0\in U$, and \textup{(ii)} because $V(C)\setminus V(C')=\emptyset$. This contradicts our assumption. Hence $N_A(u_0)=\emptyset.$
\end{proof}

\begingroup
\renewcommand{\theclaim}{\arabic{claim}}
\begin{claim}\label{cl:independent-A}
The set $A$ is independent, and $|N_A(u)|\le1$ for every $u\in U$.
\end{claim}
\endgroup
\begin{proof}
Let $b,c\in A$ be distinct. Deleting the edges $bb^+$ and $cc^+$ from $C$ leaves two path components, $b^+Cc$ and $c^+Cb$. Thus, these subpaths are vertex-disjoint and together cover $V(C)$. By the definition of $A$, both $b^+$ and $c^+$ belong to $N_I(u_0)$. Since $u_0\notin V(C)$, the path $b^+u_0c^+$ joins their initial vertices and meets the two subpaths only at $b^+$ and $c^+$. If $bc\in E(G^*)$, then the edge $bc$ joins the terminal vertices of the two subpaths and completes a cycle $C'$ with $V(C')=V(C)\cup\{u_0\}$. If $b$ and $c$ have a common neighbor $w\in U\setminus\{u_0\}$, we may instead join their terminal vertices by the path $bwc$. Since $w\notin V(C)$ and $w\ne u_0$, this gives a cycle $C'$ with $V(C')=V(C)\cup\{u_0,w\}$.

In either case, $V(C)\cup\{u_0\}\subseteq V(C')$. Thus, $V(G^*)\setminus V(C')\subseteq V(G^*)\setminus V(C)=U$, and $C'$ is dominating since $U$ is independent. Moreover, $I\subseteq V(C)\subseteq V(C')$ and $u_0\in V(C')\cap U$, so $C'$ satisfies \textup{(i)}. Since $V(C)\setminus V(C')=\emptyset$, \textup{(ii)} also holds. This contradicts our assumption. Thus, $A$ is independent, and no two distinct vertices of $A$ have a common neighbor in $U\setminus\{u_0\}$. By Claim~\ref{cl:no-neighbor-in-A}, $N_A(u_0)=\emptyset$. Hence $|N_A(u)|\le1$ for every $u\in U$.
\end{proof}

Let $W=U\cup(I\setminus N_I(u_0))$. By the choice of $u_0$, $N_I(U)=N_I(u_0)$, so no edge joins $U$ to $I\setminus N_I(u_0)$. Since $U$ and $I$ are independent, $W$ is independent.

\begingroup
\renewcommand{\theclaim}{\arabic{claim}}
\begin{claim}\label{cl:two-vertices-meeting-W}
There exist distinct vertices $b,c\in A$ such that $N_W(b)\ne\emptyset$ and $N_W(c)\ne\emptyset$.
\end{claim}
\endgroup
\begin{proof}
Suppose to the contrary that at most one vertex of $A$ has a neighbor in $W$. Let $A_0=\{a\in A:N_W(a)=\emptyset\}$. Then $|A_0|\ge |A|-1$. By Claim~\ref{cl:independent-A}, $A$ is independent, so $A_0$ is independent. Since no edge joins $A_0$ to $W$, the set $W\cup A_0$ is independent. Every $a\in A$ lies on $C$ and is adjacent to $a^+\in I$, so $a\notin U\cup I$. Hence $A_0\cap W=\emptyset$. The predecessor map is a bijection from $N_I(u_0)$ onto $A$, so $|A|=|N_I(u_0)|$. Using $U\cap I=\emptyset$ and $|U|\ge2$, we obtain
$$
\begin{aligned}
|W\cup A_0|=|U|+|I|-|N_I(u_0)|+|A_0|\ge |U|+|I|-|N_I(u_0)|+|A|-1=|I|+|U|-1>|I|.
\end{aligned}
$$
This contradicts the maximal cardinality of $I$.
\end{proof}
By Claim~\ref{cl:two-vertices-meeting-W}, we may choose distinct vertices $b,c\in A$ each having a neighbor in $W$. If $N_U(b)\ne\emptyset$, choose $x\in N_U(b)$. If $N_U(b)=\emptyset$, let $x=b^-$, the predecessor of $b$ on $C$. In this case, $b$ has a neighbor in $W=U\cup(I\setminus N_I(u_0))$ by the choice of $b$. Since $b$ has no neighbor in $U$, such a neighbor $z$ lies in $I\setminus N_I(u_0)$. Moreover, $u_0\in U$ implies that $bu_0\notin E(G^*)$. By Lemma~\ref{lem2.2} (ii), one of $N_I(b)$ and $N_I(u_0)$ contains the other. Since $z\in N_I(b)\setminus N_I(u_0)$, we obtain $N_I(u_0)\subsetneq N_I(b)$.

\begingroup
\renewcommand{\theclaim}{\arabic{claim}}
\begin{claim}\label{cl:predecessor-neighbor}
If $N_U(b)=\emptyset$, then $b^-$ has no neighbor in $A\setminus\{b\}$.
\end{claim}
\endgroup
\begin{proof}
Assuming that $N_U(b)=\emptyset$, we claim that $b^-$ has no neighbor in $A\setminus\{b\}$. Suppose to the contrary that $qb^-\in E(G^*)$ for some
$q\in A\setminus\{b\}$. Deleting $bb^+$ and $qq^+$ from $C$ leaves the two paths $b^+Cq$ and $q^+Cb$. Since $q^+\in I$ and $b\notin I$, deleting
the last vertex $b$ from $q^+Cb$ leaves the path $q^+Cb^-$. Thus, $b^+Cq$ and $q^+Cb^-$ are vertex-disjoint and together cover $V(C)\setminus\{b\}$. Follow $b^+Cq$ from $b^+$ to $q$, take the edge $qb^-$, and traverse $q^+Cb^-$ in reverse from $b^-$ to $q^+$. Since $b^+,q^+\in N_I(u_0)$ and $u_0\notin V(C)$, the path $q^+u_0b^+$ closes this path to a cycle $C'$ with $V(C')=(V(C)\setminus\{b\})\cup\{u_0\}$.

The vertices outside $C'$ form the set $(U\setminus\{u_0\})\cup\{b\}$, which is independent because $U$ is independent and $N_U(b)=\emptyset$.
Hence $C'$ is dominating. It satisfies \textup{(i)} since $b\notin I$, $I\subseteq V(C)$ and $u_0\in V(C')\cap U$. To verify \textup{(ii)},
note that $V(C)\setminus V(C')=\{b\}$. For every $u\in U$, we have $N_I(u)\subseteq N_I(U)=N_I(u_0)\subsetneq N_I(b)$, and hence
$|N_I(b)|>|N_I(u)|$. Thus, $C'$ also satisfies \textup{(ii)}, contrary to our assumption. This proves the claim.
\end{proof}

Similarly, if $N_U(c)\ne\emptyset$, choose $y\in N_U(c)$. Otherwise, let $y=c^-$.

\begingroup
\renewcommand{\theclaim}{\arabic{claim}}
\begin{claim}\label{cl:joining-edge}
$xy\in E(G^*)$.
\end{claim}
\endgroup
\begin{proof}
If $x\in U$, then $b\in N_A(x)$ by the choice of $x$. By Claim~\ref{cl:independent-A}, $|N_A(x)|\le1$, so $N_A(x)=\{b\}$.
If $x=b^-$, then $N_U(b)=\emptyset$ by the choice of $x$. By Claim~\ref{cl:predecessor-neighbor}, $b^-$ has no neighbor in $A\setminus\{b\}$. Since $b^-b\in E(C)$ and $b\in A$, we obtain $N_A(x)=N_A(b^-)=\{b\}$. If $y\in U$, then $c\in N_A(y)$ and Claim~\ref{cl:independent-A} gives $N_A(y)=\{c\}$. If $y=c^-$, then $N_U(c)=\emptyset$. Interchanging $b$ and $c$ in Claim~\ref{cl:predecessor-neighbor}, we see that $c^-$ has no neighbor in $A\setminus\{c\}$. Since $c^-c\in E(C)$, we again obtain $N_A(y)=\{c\}$. Since $b\ne c$, the equalities $N_A(x)=\{b\}$ and $N_A(y)=\{c\}$ imply that $x\ne y$. By Claim~\ref{cl:independent-A}, $A$ is independent. Since both $x$ and $y$ have a neighbor in $A$, neither belongs to $A$. Thus, $bx$ and $cy$ are vertex-disjoint edges. The independence of $A$ gives $bc\notin E(G^*)$. Moreover, $b\notin N_A(y)$
and $c\notin N_A(x)$, so $by,cx\notin E(G^*)$. By Lemma~\ref{lem2.2} (i) applied to $bx$ and $cy$, at least one of $bc,by,cx,xy$ belongs to $E(G^*)$. Hence $xy\in E(G^*)$.
\end{proof}

\begingroup
\renewcommand{\theclaim}{\arabic{claim}}
\begin{claim}\label{cl:modified-paths}
There exist vertex-disjoint paths $P_1$ from $b^+$ to $y$ and $P_2$ from $c^+$ to $x$. Each is obtained by extending or shortening the subpath $b^+Cc$ or $c^+Cb$ by one edge at its terminal vertex.
\end{claim}
\endgroup
\begin{proof}
If $y\in U$, let $P_1$ be the path obtained by extending $b^+Cc$ along $cy$. If $y=c^-$, let $P_1=b^+Cc^-$, obtained by deleting $c$.
Similarly, if $x\in U$, extend $c^+Cb$ along $bx$ to obtain $P_2$. If $x=b^-$, let $P_2=c^+Cb^-$, obtained by deleting $b$. Since $b^+,c^+\in I$ and $b,c\notin I$, neither deletion removes an initial vertex. Thus, $P_1$ runs from $b^+$ to $y$, and $P_2$ from $c^+$ to $x$. The original subpaths are vertex-disjoint, and any appended vertex lies outside $C$. Moreover, $x\ne y$ by Claim~\ref{cl:joining-edge}. Hence $P_1$ and $P_2$ are vertex-disjoint.
\end{proof}

\textup{(i)} Let $P_1$ and $P_2$ be the vertex-disjoint paths constructed in Claim~\ref{cl:modified-paths}. Starting at $b^+$, follow $b^+u_0c^+$
and then $P_2$ from $c^+$ to $x$. By Claim~\ref{cl:joining-edge}, $xy\in E(G^*)$. Take this edge to $y$ and follow $P_1$ in reverse to $b^+$.
By construction, $V(P_1)\cup V(P_2)\subseteq V(C)\cup\{x,y\}$. Both $x$ and $y$ have a neighbor in $A$. By Claim~\ref{cl:no-neighbor-in-A},
$N_A(u_0)=\emptyset$. Thus, $u_0$ lies on neither path, and this traversal forms a cycle $C'$ containing $u_0$. The original paths together covered $V(C)$, and their modification could delete only the terminal vertices $b$ and $c$. Hence $V(C)\setminus V(C')\subseteq\{b,c\}$. As $b,c\notin I$ and $I\subseteq V(C)$, we have $I\subseteq V(C')$. The vertices outside $C'$ form the union of $U\setminus V(C')$ and $V(C)\setminus V(C')$. The first set is independent since $U$ is independent. The second is a subset of $A$ and is independent by Claim~\ref{cl:independent-A}. Moreover, a terminal vertex was deleted only if it had no neighbor in $U$, so no edge joins the two sets.
Thus, $C'$ is a dominating cycle containing $I$ and $u_0\in U$, as required
in \textup{(i)}.

\textup{(ii)} Let $v\in V(C)\setminus V(C')$. By the construction of $C'$ in \textup{(i)}, $v\in\{b,c\}$. If $v$ had a neighbor in $U$, we would
have extended the path ending at $v$ and retained $v$ on $C'$. Thus, $N_U(v)=\emptyset$. By the choice of $b$ and $c$ in Claim~\ref{cl:two-vertices-meeting-W}, $v$ has a neighbor in $W=U\cup(I\setminus N_I(u_0))$. This neighbor therefore belongs to $I\setminus N_I(u_0)$, so $N_I(v)\nsubseteq N_I(u_0)$. Since $u_0\in U$ and $N_U(v)=\emptyset$, we have $vu_0\notin E(G^*)$. By Lemma~\ref{lem2.2} (ii), one of $N_I(v)$ and $N_I(u_0)$ contains the other. Hence $N_I(u_0)\subsetneq N_I(v)$. By the choice of $u_0$, every $u\in U$ satisfies $N_I(u)\subseteq N_I(U)=N_I(u_0)\subsetneq N_I(v)$. It follows that $|N_I(v)|>|N_I(u)|$ for every $u\in U$. Thus, the dominating cycle $C'$ constructed in \textup{(i)} also satisfies \textup{(ii)}, contrary to our assumption.
\end{proof}

We now apply Lemma~\ref{lem2.7} repeatedly to obtain a cycle of order $n-1$. Let $D=\{z\in V(G^*):G^*-z\text{ has a Hamilton cycle}\}$.

\begin{lem}\label{lem2.8}
Let $I$ be a maximum independent set of $G^*$.\\
(i) There is a cycle of order $n-1$ containing $I$. In particular, $D\setminus I\ne\varnothing$.\\
(ii) Let $m=\max_{z\in D\setminus I}|N_I(z)|$, and let $C$ be a dominating cycle containing $I$. Suppose that $V(G^*)\setminus V(C)=\{r,s\}$, where $r\ne s$. If $|N_I(r)|>m$, then $s\in D$.
\end{lem}
\begin{proof}
\textup{(i)}
By Lemma~\ref{lem2.6}, there is a dominating cycle $C_0$ containing $I$. Whenever at least two vertices lie outside $C_h$, apply Lemma~\ref{lem2.7} to $C_h$ and denote the resulting cycle by $C_{h+1}$. Each $C_{h+1}$ is again a dominating cycle containing $I$.

\begingroup
\renewcommand{\theclaim}{1}
\begin{claim}\label{cl:no-repeated-cycle}
The cycles $C_0,C_1,\ldots,C_h,\ldots$ are pairwise distinct.
\end{claim}
\endgroup
\begin{proof}
Suppose to the contrary that $C_i=C_j$ for some $i<j$. For $i\le h<j$, let $A_h=V(C_{h+1})\setminus V(C_h)$ and $B_h=V(C_h)\setminus V(C_{h+1})$. By Lemma~\ref{lem2.7} (i), each $A_h$ is nonempty. Since $V(C_i)=V(C_j)$, each vertex enters as many times as it leaves. Thus,
$$A=\bigcup_{h=i}^{j-1}A_h=\bigcup_{h=i}^{j-1}B_h.$$
Choose $v\in A$ minimizing $|N_I(v)|$. Then $v\in B_h$ for some $h$. For any $u\in A_h\subseteq A$, Lemma~\ref{lem2.7} (ii) gives $|N_I(u)|<|N_I(v)|$, contrary to the choice of $v$.
\end{proof}

By Claim~\ref{cl:no-repeated-cycle}, no cycle repeats. Since $G^*$ has finitely many cycles, the process terminates at a cycle $C'$. By Lemma~\ref{lem2.7}, $|V(G^*)\setminus V(C')|\le1$. Equality holds since $G^*$ is non-Hamiltonian. Let $z$ be the unique vertex outside $C'$. Then $|V(C')|=n-1$ and $I\subseteq V(C')$, so $z\notin I$. Since $C'$ is a Hamilton cycle of $G^*-z$, we have $z\in D\setminus I$. This proves \textup{(i)}.

\textup{(ii)}
Starting with $C_0=C$, apply the procedure in \textup{(i)} and let $C_t$ be the final cycle. For $0\le h\le t$, let $U_h=V(G^*)\setminus V(C_h)$ and $L_h=\{v\in U_h:|N_I(v)|\le m\}$. We show that $L_h\subseteq\{s\}$ for every $h$. Since $U_0=\{r,s\}$ and $|N_I(r)|>m$, we have $L_0\subseteq\{s\}$. Suppose that $L_h\subseteq\{s\}$ for some $h<t$. As $|U_h|\ge2$, choose $w\in U_h\setminus\{s\}$. Then $|N_I(w)|>m$. By Lemma~\ref{lem2.7} (ii), for every $v\in U_{h+1}\setminus U_h,$
$|N_I(v)|>|N_I(w)|>m.$
Hence $L_{h+1}\subseteq L_h\subseteq\{s\}$, as required. By \textup{(i)} and its proof, $U_t=\{z\}$ for some $z\notin I$.
Since $C_t$ is a Hamilton cycle of $G^*-z$, we have $z\in D\setminus I$. By the definition of $m$, $|N_I(z)|\le m$. Thus, $z\in L_t\subseteq\{s\}$, so $z=s$ and $s\in D$. This proves \textup{(ii)}.
\end{proof}

By Lemma~\ref{lem2.8} (i), $D\setminus I\ne\varnothing$ for every maximum independent set $I$ of $G^*$. Consider all ordered pairs $(I,u)$ with $I$ a maximum independent set and $u\in D\setminus I$. First retain all pairs for which $|I\cap D|$ is maximum. Among these pairs, choose a pair $(I,u)$ for which $|N_I(u)|$ is maximum. Then for every $z\in D$
\begin{equation}\label{eq:benchmark}
|N_I(z)|\le |N_I(u)|.
\end{equation}
If $z\in D\setminus I$, then replacing $u$ by $z$ leaves $I$ unchanged. Thus, $(I,z)$ also attains the maximum of $|I\cap D|$. Thus, $(I,z)$ is among the pairs retained in the first step. Since $(I,u)$ maximizes the number of neighbors of the second vertex in the chosen independent set among these pairs, we have $|N_I(z)|\le |N_I(u)|$. If $z\in D\cap I$, then $N_I(z)=\varnothing$ because $I$ is independent. Hence $|N_I(z)|=0\le |N_I(u)|$. Since $u\in D$, the graph $G^*-u$ has a Hamilton cycle. Let $C$ be any such cycle and fix an orientation of $C$. Let $I_0=I\setminus N_I(u)$. In the next two lemmas, predecessors and successors are taken on $C$ unless another cycle is specified.

\begin{lem}\label{lem2.9}
The following statements hold.\\
(i) The sets $N_{G^*}(u)^-\cup\{u\}$ and $N_{G^*}(u)^+\cup\{u\}$ are independent.\\
(ii) Each of the sets $N_I(u)^-$ and $N_I(u)^+$ contains exactly one vertex with a neighbor in $I_0$. Let $a$ denote the unique such vertex in $N_I(u)^-$. Then $N_I(u)\subsetneq N_I(a)$, $ua^-\notin E(G^*)$, and $N_I(u)^-\setminus D=\{a\}$.\\
(iii) For each $z\in N_{G^*}(u)\setminus I$, both $z^-$ and $z^+$ belong to $I_0$.
\end{lem}
\begin{proof}
\textup{(i)}
Let $p\in N_{G^*}(u)^-$. Then $p^+\in N_{G^*}(u)$. If $up\in E(G^*)$, then replacing the edge $pp^+$ of $C$ by the path
$pup^+$ would yield a Hamilton cycle of $G^*$, a contradiction. Thus, $N_{G^*}(u)^-\cap N_{G^*}(u)=\emptyset$. Suppose that $pq\in E(G^*)$ for two distinct vertices $p,q\in N_{G^*}(u)^-$. Deleting the edges $pp^+$ and $qq^+$ from $C$ leaves two vertex-disjoint paths $p^+Cq$ and $q^+Cp$ that together cover $V(C)$. The edge $pq$ joins the terminal vertices of the two paths, and the path $p^+uq^+$ joins their initial vertices. Together they form a Hamilton cycle of $G^*$, a contradiction. Thus, $N_{G^*}(u)^-$ is independent. Since $u$ has no neighbor in $N_{G^*}(u)^-$, the set $N_{G^*}(u)^-\cup\{u\}$ is also independent. Reversing the orientation of $C$ gives the same conclusion for $N_{G^*}(u)^+\cup\{u\}$.

\textup{(ii)} We first show that for every $p\in N_{G^*}(u)^-\setminus D$,
\begin{equation}\label{eq:predecessor-conditions}
 up^-\notin E(G^*)\qquad\text{and}\qquad
 N_{G^*}(p^-)\cap N_{G^*}(u)^-=\{p\}.
\end{equation}
Since $p\in N_{G^*}(u)^-$, we have $up^+\in E(G^*)$. If $up^-\in E(G^*)$, then replacing the subpath $p^-pp^+$ of $C$
by $p^-up^+$ yields a cycle with vertex set $(V(C)\setminus\{p\})\cup\{u\}=V(G^*)\setminus\{p\}$. This is a Hamilton cycle of $G^*-p$, contrary to $p\notin D$. Thus, $p^-\notin N_{G^*}(u)$. By \textup{(i)}, the set $N_{G^*}(u)^-$ is independent. Since $p\in N_{G^*}(u)^-$ and $p^-p\in E(C)$, we have $p^-\notin N_{G^*}(u)^-$. Suppose that $p^-q\in E(G^*)$ for some $q\in N_{G^*}(u)^-\setminus\{p\}$. Deleting $p$ and the edge $qq^+$ from $C$ leaves two vertex-disjoint
paths $p^+Cq$ and $q^+Cp^-$ that together cover $V(C)\setminus\{p\}$. The edge $qp^-$ joins their terminal vertices. Since $p^+,q^+\in N_{G^*}(u)$, the path $p^+uq^+$ joins their initial vertices. The resulting cycle contains every vertex of $G^*$ except $p$, contrary to $p\notin D$. Thus, $p$ is the only neighbor of $p^-$ in $N_{G^*}(u)^-$. This proves~\eqref{eq:predecessor-conditions}.

\begingroup
\renewcommand{\theclaim}{1}
\begin{claim}\label{cl:adjacent-predecessors}
If $p,q\in N_{G^*}(u)^-\setminus D$ are distinct, then $p^-q^-\in E(G^*)$.
\end{claim}
\endgroup
\begin{proof}
By \textup{(i)}, $pq\notin E(G^*)$, so $p$ and $q$ are not consecutive on $C$. Since distinct vertices on $C$ have distinct predecessors, the edges $p^-p$ and $q^-q$ are vertex-disjoint. Applying~\eqref{eq:predecessor-conditions} first to $p$ and then to $q$, we obtain $p^-q\notin E(G^*)$ and $pq^-\notin E(G^*)$. By Lemma~\ref{lem2.2} \textup{(i)}, at least one edge joins $\{p^-,p\}$ to $\{q^-,q\}$. Thus, $p^-q^-\in E(G^*)$.
\end{proof}

\begingroup
\renewcommand{\theclaim}{2}
\begin{claim}\label{cl:predecessor-larger-neighborhood}
There is a vertex $a\in N_I(u)^-$ such that $N_{I_0}(a)\ne\emptyset$ and $N_I(u)\subsetneq N_I(a)$.
\end{claim}
\endgroup
\begin{proof}
Each vertex of $N_I(u)$ has its predecessor outside $I$, since $I$ is independent. Distinct vertices on $C$ have distinct predecessors, so $|N_I(u)^-|=|N_I(u)|$. By \textup{(i)}, $N_I(u)^-\cup\{u\}$ is independent. Moreover, $u$ has no neighbor in $I_0=I\setminus N_I(u)$. If no edge joined $N_I(u)^-$ to $I_0$, then $I_0\cup N_I(u)^-\cup\{u\}$ would be
an independent set of order $|I_0|+|N_I(u)|+1=|I|+1$, a contradiction. Choose an edge $ar$ with $a\in N_I(u)^-$ and $r\in I_0$. Fix $z\in N_I(u)$. By \textup{(i)}, $au\notin E(G^*)$. Since $r\in I_0$ and $I$ is independent, neither $ru$ nor $rz$ is an edge. Applying Lemma~\ref{lem2.2} \textup{(i)} to the disjoint edges $ar$ and $uz$, we obtain $az\in E(G^*)$. Thus, $N_I(u)\subseteq N_I(a)$, and the inclusion is strict since $r\in N_I(a)\setminus N_I(u)$.
\end{proof}

Fix $a$ as in Claim~\ref{cl:predecessor-larger-neighborhood}. By~\eqref{eq:benchmark}, $a\notin D$. Taking $p=a$ in~\eqref{eq:predecessor-conditions}, we obtain $ua^-\notin E(G^*)$.

\begingroup
\renewcommand{\theclaim}{3}
\begin{claim}\label{cl:remaining-predecessors}
Every vertex $b\in N_{G^*}(u)^-\setminus(I\cup\{a\})$ belongs to $D$ and has no neighbor in $I_0$.
\end{claim}
\endgroup
\begin{proof}
Suppose that $p\notin D$ for some $p\in N_{G^*}(u)^-\setminus(I\cup\{a\})$. Since $a$ and $p$ are distinct vertices of $N_{G^*}(u)^-\setminus D$, Claim~\ref{cl:adjacent-predecessors} implies $a^-p^-\in E(G^*)$. By \textup{(i)}, $ap\notin E(G^*)$, so deleting $a$ and $p$ from $C$ leaves the two vertex-disjoint paths $a^+Cp^-$ and $p^+Ca^-$. The edge $a^-p^-$ joins their terminal vertices, and the path $a^+up^+$ joins their initial vertices. The resulting cycle $C'$ has vertex set $V(G^*)\setminus\{a,p\}$. Since $a,p\notin I$ and $ap\notin E(G^*)$, $C'$ is a dominating cycle containing $I$.
By~\eqref{eq:benchmark} and $u\in D\setminus I$, we have $|N_I(u)|=\max_{z\in D\setminus I}|N_I(z)|$. Claim~\ref{cl:predecessor-larger-neighborhood} gives $|N_I(a)|>|N_I(u)|$. Applying Lemma~\ref{lem2.8} \textup{(ii)} to $C'$ with $(r,s)=(a,p)$, we obtain $p\in D$, a contradiction. Thus, $N_{G^*}(u)^-\setminus(I\cup\{a\})\subseteq D$. If a vertex $b$ of this set had a neighbor $s\in I_0$, then $s\in N_I(b)\setminus N_I(u)$. By \textup{(i)}, $bu\notin E(G^*)$. Lemma~\ref{lem2.2} \textup{(ii)} then implies $N_I(u)\subsetneq N_I(b)$, contrary to~\eqref{eq:benchmark} for $b\in D$.
\end{proof}

By Claim~\ref{cl:predecessor-larger-neighborhood}, vertex $a$ has a neighbor in $I_0$. Since $N_I(u)^-\cap I=\emptyset$, every $b\in N_I(u)^-\setminus\{a\}$ belongs to $N_{G^*}(u)^-\setminus(I\cup\{a\})$. By Claim~\ref{cl:remaining-predecessors},
each such $b$ belongs to $D$ and has no neighbor in $I_0$. Thus, $a$ is the unique vertex of $N_I(u)^-$ with a neighbor in $I_0$. Reversing the orientation of $C$ interchanges predecessors and successors, so exactly one vertex of $N_I(u)^+$ has a neighbor in $I_0$. For the vertex $a$ chosen in $N_I(u)^-$, Claim~\ref{cl:predecessor-larger-neighborhood}
gives $N_I(u)\subsetneq N_I(a)$. Since $a\notin D$, taking $p=a$ in~\eqref{eq:predecessor-conditions} yields $ua^-\notin E(G^*)$. Finally, $a\notin D$ and $N_I(u)^-\setminus\{a\}\subseteq D$, so $N_I(u)^-\setminus D=\{a\}$. This proves \textup{(ii)}.

\textup{(iii)} Let $B=N_{G^*}(u)^-\setminus I$. By \textup{(i)}, $B\cup\{u\}$ is independent. By Claim~\ref{cl:remaining-predecessors}, no vertex of $B\setminus\{a\}$ has a neighbor in $I_0$. Moreover, $u$ has no neighbor in $I_0=I\setminus N_I(u)$. Thus, $I_0\cup(B\setminus\{a\})\cup\{u\}$ is independent. Since $a\in B$ and $u\notin I\cup V(C)$, its order is $|I_0|+|B|$. By the choice of $I$, we have $|B|\le |I|-|I_0|=|N_I(u)|$. The vertices of $N_I(u)$ have distinct predecessors on $C$, all outside $I$ since $I$ is independent. Hence $N_I(u)^-\subseteq B$ and $|N_I(u)^-|=|N_I(u)|\ge |B|$. Thus, $N_{G^*}(u)^-\setminus I=N_I(u)^-$.

Let $z\in N_{G^*}(u)\setminus I$. If $z^-\notin I$, then $z^-\in N_{G^*}(u)^-\setminus I=N_I(u)^-$. Its successor on $C$
would therefore belong to $N_I(u)$, contrary to $z\notin I$. Thus, $z^-\in I$. By \textup{(i)}, $uz^-\notin E(G^*)$, so
$z^-\in I_0$. In the reverse orientation of $C$, the predecessor of $z$ is $z^+$. The preceding argument then yields $z^+\in I_0$. This proves \textup{(iii)}.
\end{proof}

Let $K_0=\{u\}\cup\bigl(N_I(u)^-\setminus\{a\}\bigr)$ and $I'=I_0\cup K_0.$ We use Lemma~\ref{lem2.9} to show that $I'$ is a second maximum independent set and that $I\cap I'=I_0\ne\emptyset$.

\begin{lem}\label{lem2.10}
The following statements hold.\\
(i) The set $I'$ is a maximum independent set of $G^*$. Moreover, $N_I(u)\subseteq D$ and $|I'\cap D|=|I\cap D|$.\\
(ii) There exists a vertex $v\in N_I(u)\setminus I'$ such that $N_{I'}(v)=K_0$ and $|N_{I'}(v)|=|N_I(u)|$. For this vertex $v$, we have $I\cap I'=I\setminus N_I(u)=I'\setminus N_{I'}(v)=I_0\ne\emptyset.$
\end{lem}
\begin{proof}
\textup{(i)} By Lemma~\ref{lem2.9} (i), $K_0$ is independent. Each vertex of $N_I(u)^-$ precedes a vertex of $I$ on $C$ and hence lies outside $I$. By Lemma~\ref{lem2.9} (ii), every vertex of $N_I(u)^-\setminus\{a\}$ belongs to $D$ and has no neighbor in $I_0$. By the choice of $u$, we have $u\in D\setminus I$. Since $I_0=I\setminus N_I(u)$, we also have $N_{I_0}(u)=\emptyset$. Thus, $K_0\subseteq D\setminus I$ and $I'=I_0\cup K_0$ is independent.
The vertices of $N_I(u)$ have distinct predecessors on $C$. Replacing $a$ by $u$ in $N_I(u)^-$ therefore yields $|K_0|=|N_I(u)|$. Hence $|I'|=|I_0|+|K_0|=|I|$, so $I'$ is a maximum independent set.

By Lemma~\ref{lem2.8} (i), we may choose $w\in D\setminus I'$. Comparing $(I',w)$ with $(I,u)$ in the first extremal choice, we obtain $|I'\cap D|\le |I\cap D|$. Since $I'$ is obtained from $I$ by replacing $N_I(u)$ with $K_0\subseteq D$, we have
$$0\ge |I'\cap D|-|I\cap D|=|K_0|-|N_I(u)\cap D|=|N_I(u)\setminus D|\ge0.$$
Thus, $N_I(u)\subseteq D$ and $|I'\cap D|=|I\cap D|$.

\textup{(ii)} The sets $N_I(u)$ and $K_0$ are disjoint and independent. The vertex $u$ is adjacent to $a^+\in N_I(u)$, and each vertex of $K_0\setminus\{u\}$ has its successor in $N_I(u)$. Thus, $N_{K_0}(N_I(u))=K_0$. By Lemma~\ref{lem2.2} (ii), there is a vertex $v\in N_I(u)$ such that $N_{K_0}(v)=K_0$. Since $v\in I\setminus I_0$ and $K_0\cap I=\emptyset$, we have $v\notin I'$. By \textup{(i)}, $v\in N_I(u)\subseteq D$. Thus, $v\in D\setminus I'$.
Since $I$ is independent, $v$ has no neighbor in $I_0$. Hence $N_{I'}(v)=K_0$ and $|N_{I'}(v)|=|K_0|=|N_I(u)|$. Finally, $I'=I_0\cup K_0$ and $K_0\cap I=\emptyset$. Together with $N_{I'}(v)=K_0$, this yields $I\cap I'=I\setminus N_I(u)=I'\setminus N_{I'}(v)=I_0$. By Lemma~\ref{lem2.9} (ii), vertex $a$ has a neighbor in $I_0$, so we have $I_0\ne\emptyset$.
\end{proof}

\section{Proof of Theorem~\ref{thm:main}}
\label{sec:final-cut}

\begin{proof}[\normalfont\bfseries Proof of Theorem~\ref{thm:main}]

Suppose to the contrary that $G^*$ is a non-Hamiltonian $3/2$-tough $2K_2$-free graph of order $n\ge 3$. As observed in Section~\ref{sec:structural}, $n\ge 5$. Recall that $D=\{z\in V(G^*):G^*-z\text{ has a Hamilton cycle}\}.$ By Lemma~\ref{lem2.8} (i), for every maximum independent set $I$, there is a vertex $u\in D\setminus I$. Among all such pairs $(I,u)$, choose one for which $|I\cap D|$ is maximum and, subject to this, $|N_I(u)|$ is maximum. Subject to both conditions, choose $(I,u)$ so that $d_{G^*}(u)$ is maximum.
Let $C$ be an oriented Hamilton cycle of $G^*-u$. Throughout the proof, predecessors and successors without a subscript are taken on $C$. Set $I_0=I\setminus N_I(u)$. By Lemma~\ref{lem2.9} (ii), there is a unique vertex $a\in N_I(u)^-$ with a neighbor in $I_0$. Set $K_0=\{u\}\cup\bigl(N_I(u)^-\setminus\{a\}\bigr)$ and $I'=I_0\cup K_0.$ By Lemma~\ref{lem2.10}, $I'$ is a maximum independent set, and there is a vertex $v\in N_I(u)\cap(D\setminus I')$ such that $N_{I'}(v)=K_0$ and $|I'\cap D|=|I\cap D|$ and $|N_{I'}(v)|=|N_I(u)|.$ Moreover, 
$I\cap I'=I\setminus N_I(u)=I'\setminus N_{I'}(v)=I_0\ne\emptyset.$

We shall prove the theorem by deriving two incompatible bounds on $|N_{G^*}(I_0)|$. Since $I_0$ is a nonempty independent set and $u\notin I_0\cup N_{G^*}(I_0)$, the second assertion of Lemma~\ref{lem2.1} gives
\begin{equation}\label{eq:NGI0-lower}
2|N_{G^*}(I_0)|\ge 3(|I_0|+1).
\end{equation}

To obtain an upper bound on $|N_{G^*}(I_0)|$, we count the edges of a suitable Hamilton path that are incident with $I_0$.
Since $a^+\in N_I(u)$, the path $P_0=ua^+Ca^-$ is a Hamilton path of $G^*-a$. Let $W$ be the set of initial vertices of all oriented Hamilton paths of $G^*-a$ that end at $a^-$. Apparently, $u\in W$. Fix $w\in W$ and choose an oriented Hamilton path $Q$ of $G^*-a$ from $w$ to $a^-$. Suppose that $z$ is an internal vertex of $Q$ with $wz\in E(G^*)\setminus E(Q)$, and let $y$ be the predecessor of $z$ on $Q$. Replacing $yz$ by $wz$ gives a Hamilton path of $G^*-a$ from $y$ to $a^-$, so $y\in W$. We call this operation a \emph{rotation of $Q$ at $z$}. With $a^-$ fixed, we first determine which vertices can occur as the initial vertex after at most one rotation of $P_0$.

\begingroup
\renewcommand{\theclaim}{1}
\begin{claim}\label{cl:one-rotation}
For every $x\in K_0\cup\bigl(N_{G^*}(u)\setminus I\bigr)^-$, a Hamilton path of $G^*-a$ from $x$ to $a^-$ can be obtained
from $P_0$ by at most one rotation.
\end{claim}
\endgroup
\begin{proof}
Fix $x\in K_0\cup\bigl(N_{G^*}(u)\setminus I\bigr)^-$. If $x=u$, then $P_0$ itself is the required path. For $x\neq u$, we now show that rotating $P_0$ at $x^+$ gives a Hamilton path of $G^*-a$ from $x$ to $a^-$. If $x\in K_0\setminus\{u\}$, then $x\in N_I(u)^-\setminus\{a\}$ and $x^+\in N_I(u)\setminus\{a^+\}$. If $x\in\bigl(N_{G^*}(u)\setminus I\bigr)^-$, then
$x^+\in N_{G^*}(u)\setminus I$. Since $a\in N_I(u)^-$ by Lemma~\ref{lem2.9} (ii), we have $a^+\in N_I(u)\subseteq I$.
Thus in either case $x^+\in N_{G^*}(u)\setminus\{a^+\}$.

By Lemma~\ref{lem2.9} (i) and (ii), neither $a$ nor $a^-$ is adjacent to $u$. Since $x^+\in N_{G^*}(u)$, $x^+\notin\{a,a^-\}$. Thus $x^+$ lies on $P_0$ and is distinct from both endvertices $u$ and $a^-$. Since $x^+\ne a^+$, $ux^+$ is not an edge of $P_0$. Thus we may rotate $P_0$ at $x^+$ by replacing $xx^+$ with $ux^+$, obtaining a Hamilton path of $G^*-a$ from $x$ to $a^-$.
\end{proof}

In the following, we shall rotate a path obtained in Claim~\ref{cl:one-rotation} once more and then  conclude that the new initial vertex belongs to $I'$.

\begingroup
\renewcommand{\theclaim}{2}
\begin{claim}\label{cl:possible-ends}
$W\subseteq I'$.
\end{claim}
\endgroup

\begin{proof}
For $w\in W$, let $Q$ be a Hamilton path of $G^*-a$ from $w$ to $a^-$. We first prove that $W$ is independent. If $wa\in E(G^*)$, then $awQa^-a$ is a Hamilton cycle of $G^*$, a contradiction. If $wa^-\in E(G^*)$, then $wQa^-w$ is a Hamilton cycle of $G^*-a$, contrary to $a\notin D$ by Lemma~\ref{lem2.9} (ii). Thus every vertex of $W$ is adjacent to neither $a$ nor $a^-$. Any edge with both ends in $W$ would therefore induce a copy of $2K_2$ together with $aa^-$. Hence $W$ is independent.

Suppose now that $w\in W\setminus I'$. Since $I'$ is a maximum independent set, $w$ has a neighbor $q\in I'$. By Claim~\ref{cl:one-rotation}, $K_0\subseteq W$. Since $W$ is independent, $q\notin K_0$. Thus $q\in I_0=I\setminus N_I(u)$. In particular, $w\notin I$ and $q\in N_I(w)\setminus N_I(u)$. Also, $wu\notin E(G^*)$ since $u,w\in W$. By Lemma~\ref{lem2.2} (ii), $N_I(u)\subsetneq N_I(w)$. It follows from~\eqref{eq:benchmark} that $w\notin D$.

Let $w^+_Q$ denote the successor of $w$ on $Q$.  Since $n\ge 5$, the edges $ww^+_Q$ and $aa^-$ are vertex-disjoint.
Since $w$ is adjacent to neither $a$ nor $a^-$, Lemma~\ref{lem2.2} (i) gives $w^+_Q a\in E(G^*)$ or $w^+_Q a^-\in E(G^*)$.
If $w^+_Q a\in E(G^*)$, then $w^+_Q Q a^-\, a\, w^+_Q$ is a Hamilton cycle of $G^*-w$, contrary to $w\notin D$. Hence
$w^+_Q a^-\in E(G^*)$, and $C_0=w^+_Q Q a^-\, w^+_Q$ is a cycle of order $n-2$. The only vertices outside $C_0$ are
$a$ and $w$, which are nonadjacent and both lie outside $I$. Thus $C_0$ is a dominating cycle containing $I$. By Lemma~\ref{lem2.9} (ii) and \eqref{eq:benchmark}, $|N_I(a)|>|N_I(u)|=\max_{z\in D\setminus I}|N_I(z)|$. Applying Lemma~\ref{lem2.8} (ii) to $C_0$ with $(r,s)=(a,w)$ gives $w\in D$, a contradiction. Hence $W\subseteq I'$.
\end{proof}

To bound $|N_{G^*}(I_0)|$ by counting edges of $P_0$, we first give a sufficient condition for a vertex to have a neighbor in $I'$ along $P_0$.

\begingroup
\renewcommand{\theclaim}{3}
\begin{claim}\label{cl:path-neighbor}
If a vertex $z$ has a neighbor in $K_0\cup(N_{G^*}(u)\setminus I)^-$, then $z$ has a neighbor in $I'$ along $P_0$.
\end{claim}
\endgroup
\begin{proof}
Let $w\in K_0\cup\bigl(N_{G^*}(u)\setminus I\bigr)^-$ such that $zw\in E(G^*)$. By Claim~\ref{cl:one-rotation}, there is a Hamilton path $Q$ of $G^*-a$ from $w$ to $a^-$ obtained from $P_0$ by at most one rotation. Since $u,w\in W\subseteq I'$ and $I'$ is independent, $z\ne u$. If $z=a$, then $wz\in E(G^*)$ gives the Hamilton cycle $wQa^-aw$ of $G^*$. If $z=a^-$, then $wz$ closes $Q$ to a Hamilton cycle of $G^*-a$, contrary to $a\notin D$ by Lemma~\ref{lem2.9} (ii). Thus $z\notin\{a,a^-\}$. It follows that $z$ is an internal vertex of $Q$.

If $zw\in E(P_0)$, then $w\in I'$ is the required neighbor of $z$. Assume that $zw\notin E(P_0)$, and let $y$ be the predecessor of $z$ on $Q$ oriented from $w$ to $a^-$. We first show that $yz\in E(P_0)$. If $Q\ne P_0$, let $q$ be the pivot of the rotation that produced $Q$ from $P_0$ by replacing $qw$ with $qu$. Since $qw\in E(P_0)$ and $zw\notin E(P_0)$, we have $q\ne z$. In particular, $yz\in E(P_0)$ and $wz\notin E(Q)$.

It remains to show that $y\in I'$. Since $wz\notin E(Q)$, we may rotate $Q$ at $z$ by replacing $yz$ with $wz$. This gives a Hamilton path of $G^*-a$ from $y$ to $a^-$, so $y\in W$. By Claim~\ref{cl:possible-ends}, $y\in I'$. Hence $y$ is the required neighbor of $z$ along $P_0$.
\end{proof}

For $z\in N_{G^*}(I_0)$, we now show that the neighbor in $I'$ along $P_0$ given by Claim~\ref{cl:path-neighbor} lies in $I_0$.

\begingroup
\renewcommand{\theclaim}{4}
\begin{claim}\label{cl:no-cut-edge}
For $z\in N_{G^*}(I_0)$ and $y\in I'$, if $zy\in E(P_0)$, then $y\in I_0$.
\end{claim}
\endgroup

\begin{proof}
Let $k=|N_I(u)|=|K_0|$, and orient $P_0$ from $u$ to $a^-$. We first count the edges of $P_0$ incident with $K_0$. By
Lemma~\ref{lem2.9} (i), $K_0\cup\{a\}$ is independent. Since $aa^-\in E(C)$, we have $a^-\notin K_0$. Thus $u$ is the only
endvertex of $P_0$ in $K_0$. It is incident with one edge of $P_0$, and each of the other $k-1$ vertices of $K_0$ is incident with two. As $K_0$ is independent, no edge is counted twice. Hence exactly $2k-1$ edges of $P_0$ are incident with $K_0$. We now identify these edges and show that the end outside $K_0$ of each edge has no neighbor in $I_0$.

For each $x\in N_I(u)$, take the edge of $P_0$ entering $x$. This edge is $x^-x$ if $x\ne a^+$ and $ua^+$ if $x=a^+$.
In either case the initial vertex belongs to $K_0$. This gives $k$ distinct edges, one for each $x\in N_I(u)$.
Their ends outside $K_0$ lie in $I$ and hence have no neighbor in $I_0$.

To find the remaining $k-1$ edges, consider the vertices $s\in N_I(u)^+$ that have no neighbor in $I_0$. There are exactly
$k-1$ such vertices by Lemma~\ref{lem2.9} (ii). We select one further edge for each such $s$. Let $x=s^-\in N_I(u)$.

If $s\in K_0$, select $xs$. Since $a$ has a neighbor in $I_0$, we have $s\ne a$, so $xs$ is the edge of $P_0$ leaving $x$.
It therefore differs from the edge entering $x$ selected earlier. Its end outside $K_0$ is $x\in I$.

If $s\notin K_0$, then $s\notin I$ because $s$ is adjacent to $x\in I$. Thus $s\notin I'=I_0\cup K_0$. By the maximality of $I'$, $s$ has a neighbor in $I'$, which must belong to $K_0$ since $s$ has no neighbor in $I_0$. By Claim~\ref{cl:path-neighbor}, there is a neighbor $t$ of $s$ in $I'$ along $P_0$ such that $t$ must belong to $K_0$. Select the edge $st$. Its end outside $K_0$ is $s$, which was chosen to have no neighbor in $I_0$.

It remains to check that these selections account for all $2k-1$ edges. For each $x\in N_I(u)$, we selected the edge entering $x$. If $x^+\in K_0$ and $x^+$ has no neighbor in $I_0$, we also selected the edge leaving $x$. These edges are distinct, and their ends outside $K_0$ identify the corresponding vertices $x$. Every other selected edge has a distinct vertex $s\notin I$ as its end outside $K_0$. Thus we have found $k+(k-1)=2k-1$ distinct edges, and in every case the end outside $K_0$ has no neighbor in $I_0$.

Consequently, if $zy\in E(P_0)$ with $z\in N_{G^*}(I_0)$ and $y\in I'$, then $y\notin K_0$. Since $I'=I_0\cup K_0$, we have $y\in I_0$, as claimed.
\end{proof}

To complete the count on $P_0$, we first express $N_{G^*}(I_0)$ in terms of the neighborhoods of $u$ and $v$. By Lemma~\ref{lem2.9} (iii), if $z\in N_{G^*}(u)\setminus I$, then both the predecessor $z^-$ and the successor $z^+$ of $z$ on $C$ belong to $I\setminus N_I(u)=I_0$. Since $v\in D$, fix an oriented Hamilton cycle $C'$ of $G^*-v$. The equalities $|I'\cap D|=|I\cap D|$ and $|N_{I'}(v)|=|N_I(u)|$ show that $(I',v)$ also attains the first two maxima. Applying the same lemma to $(I',v)$ and $C'$, we obtain that for every $z\in N_{G^*}(v)\setminus I'$, both the predecessor and the successor
of $z$ on $C'$ belong to $I'\setminus N_{I'}(v)=I_0$. Conversely, let $r\in I_0$ and $z\in N_{G^*}(r)$. Since $r$ is adjacent to neither $u$ nor $v$,and $uv$ is an edge, $2K_2$-freeness applied to $rz$ and $uv$ gives $zu\in E(G^*)$ or $zv\in E(G^*)$. Both $I$ and $I'$ are independent and contain $r$, so $z\notin I\cup I'$. Thus
\begin{equation}\label{eq:neighborhood}
N_{G^*}(I_0)=(N_{G^*}(u)\setminus I)\cup(N_{G^*}(v)\setminus I').
\end{equation}

We use the cycle $C'$ to bound the number of vertices in $N_{G^*}(I_0)$ that have no neighbor in $I_0$ along $P_0$.
Let $Z$ be the set of vertices $z\in N_{G^*}(I_0)$ for which no edge of $P_0$ joins $z$ to $I_0$. We use $C'$ to bound $|Z|$. Fix $z\in Z$. If $z$ had a neighbor in $K_0\cup(N_{G^*}(u)\setminus I)^-$, then Claim~\ref{cl:path-neighbor}
would give a neighbor of $z$ in $I'$ along $P_0$. Since $z\in N_{G^*}(I_0)$, Claim~\ref{cl:no-cut-edge} would force this
neighbor to lie in $I_0$, contrary to $z\in Z$. Hence $z$ has no neighbor in $K_0\cup(N_{G^*}(u)\setminus I)^-$.

Since $u\in K_0$, we have $zu\notin E(G^*)$. By \eqref{eq:neighborhood}, $z\in N_{G^*}(v)\setminus I'$. Let $y$
be the successor of $z$ on $C'$. Lemma~\ref{lem2.9} (iii), applied to $(I',v)$ and $C'$, gives $y\in I_0$. Since $zy\in E(C')$ and $z$ has no neighbor in $(N_{G^*}(u)\setminus I)^-$, we have
$$ y\in I_0\setminus\bigl(N_{G^*}(u)\setminus I\bigr)^-.$$
Distinct vertices of $Z$ have distinct successors on $C'$. Moreover, by Lemma~\ref{lem2.9} (iii), the vertices of
$N_{G^*}(u)\setminus I$ have distinct predecessors on $C$ in $I_0$. Therefore,
$$|Z|\le \bigl|I_0\setminus\bigl(N_{G^*}(u)\setminus I\bigr)^-\bigr| =|I_0|-|N_{G^*}(u)\setminus I|.$$

Since at most $|I_0|-|N_{G^*}(u)\setminus I|$ vertices of $N_{G^*}(I_0)$ have no neighbor in $I_0$ along $P_0$, at least
$|N_{G^*}(I_0)|-\bigl(|I_0|-|N_{G^*}(u)\setminus I|\bigr)$ vertices of $N_{G^*}(I_0)$ are joined to $I_0$ by an edge of $P_0$. For each $z\in N_{G^*}(u)\setminus I$, Lemma~\ref{lem2.9} (iii) gives $z^-,z^+\in I_0$. Since $ua\notin E(G^*)$, we have $z\ne a$. Also, $z^-\ne a$ and $z^+\ne a$ because $a\notin I_0$. Hence both $z^-z$ and $zz^+$ belong to $P_0$. Thus each vertex of $N_{G^*}(u)\setminus I$ is joined to $I_0$ by two edges of $P_0$.

Since $I_0$ is independent, every edge of $P_0$ incident with $I_0$ has exactly one end in $N_{G^*}(I_0)$. Each vertex of $N_{G^*}(I_0)$ having a neighbor in $I_0$ along $P_0$ contributes at least one edge to the count. Each $z\in N_{G^*}(u)\setminus I$ contributes two such edges, $z^-z$ and $zz^+$, giving one additional edge for each $z\in N_{G^*}(u)\setminus I$. Counting the same edges at their ends in $I_0$ gives at most $2|I_0|$ edges, since every vertex of $P_0$
has degree at most two. Therefore,
$$ 2|I_0|\ge |N_{G^*}(I_0)|-\bigl(|I_0|-|N_{G^*}(u)\setminus I|\bigr)+|N_{G^*}(u)\setminus I|.$$
Rearranging gives
$$|N_{G^*}(I_0)|+2|N_{G^*}(u)\setminus I|\le 3|I_0|.$$

Since $|I'\cap D|=|I\cap D|$ and $|N_{I'}(v)|=|N_I(u)|$, the final choice of $(I,u)$ gives $d_{G^*}(u)\ge d_{G^*}(v)$.
Consequently,
\begin{equation}\label{eq:ab-compare}
\begin{aligned}
|N_{G^*}(u)\setminus I|=d_{G^*}(u)-|N_I(u)|\ge d_{G^*}(v)-|N_{I'}(v)|=|N_{G^*}(v)\setminus I'|.
\end{aligned}
\end{equation}
By \eqref{eq:neighborhood} and \eqref{eq:ab-compare},
$|N_{G^*}(I_0)|\le |N_{G^*}(u)\setminus I|+|N_{G^*}(v)\setminus I'|\le 2|N_{G^*}(u)\setminus I|.$
It follows that
$$2|N_{G^*}(I_0)|\le |N_{G^*}(I_0)|+2|N_{G^*}(u)\setminus I|\le 3|I_0|,$$
contrary to \eqref{eq:NGI0-lower}. This proves Theorem~\ref{thm:main}.
\end{proof}

\vspace{5mm}
\noindent
{\bf Declaration of competing interest}
\vspace{3mm}

The authors declare that they have no known competing financial interests or personal relationships that could have appeared to influence the work reported in this paper.

\vspace{5mm}
\noindent
{\bf Data availability}
\vspace{3mm}

No data was used for the research described in this paper.

\end{document}